\documentclass[11pt,oneside,reqno]{amsart}
\usepackage[T1]{fontenc}
\usepackage{lmodern}
\usepackage[letterpaper,textwidth=6.1in,textheight=9.35in,centering]{geometry}
\usepackage{amssymb,mathtools,booktabs,microtype}
\usepackage{xcolor}
\definecolor{ink}{HTML}{174866}
\usepackage[colorlinks=true,allcolors=ink,bookmarksnumbered=true]{hyperref}
\hypersetup{pdftitle={The First Fundamental Theorem for the Adjoint Action
of the Special Euclidean Group on Multiple Twists},
pdfauthor={Nathan Nichols},
pdfsubject={Polynomial invariants and the normalization of first jets.},
pdfkeywords={Invariant theory, special Euclidean group, adjoint action, jet schemes, normalization, conductor}}
\newtheorem{theorem}{Theorem}[section]
\newtheorem{lemma}[theorem]{Lemma}
\newtheorem{proposition}[theorem]{Proposition}
\newtheorem{corollary}[theorem]{Corollary}
\theoremstyle{definition}
\newtheorem{example}[theorem]{Example}
\newcommand{\C}{\mathbb C}
\newcommand{\R}{\mathbb R}
\newcommand{\kk}{\mathbf{k}}
\newcommand{\SO}{\mathrm{SO}}
\newcommand{\OO}{\mathrm{O}}
\newcommand{\SE}{\mathrm{SE}}
\newcommand{\SL}{\mathrm{SL}}
\newcommand{\Sym}{\operatorname{Sym}}
\newcommand{\Spec}{\operatorname{Spec}}
\newcommand{\rank}{\operatorname{rank}}
\newcommand{\adj}{\operatorname{adj}}
\newcommand{\vol}{\operatorname{vol}}
\newcommand{\im}{\operatorname{im}}
\newcommand{\quot}{\mathbin{/\mkern-6mu/}}
\newcommand{\frc}{\mathfrak c}
\newcommand{\ext}{\Lambda}
\newcommand{\pair}[2]{\langle #1,#2\rangle}
\newcommand{\doi}[1]{\href{https://doi.org/#1}{doi:\nolinkurl{#1}}}
\newcommand{\arxiv}[1]{\href{https://arxiv.org/abs/#1}{arXiv:#1}}
\numberwithin{equation}{section}
\allowdisplaybreaks[1]
\title[Polynomial invariants of multiple twists]%
{The First Fundamental Theorem for the Adjoint Action of the Special
Euclidean Group on Multiple Twists}
\author{Nathan Nichols}
\thanks{Email: \href{mailto:nathan.m.nichols@proton.me}{\texttt{nathan.m.nichols@proton.me}}.}
\date{17 December 2026}
\begin{document}
\begin{abstract}
For an ordered collection of vectors in oriented three-space, do the
rotation invariants and their first derivatives generate all polynomial
invariants of the first-order data under moving frames? We prove that
they do precisely for collections of at most five vectors. For larger
collections it suffices to adjoin all six-column minors of the matrix of
first-order data. This gives a first fundamental theorem for the diagonal
adjoint action of $\SE(3)$. We identify the resulting extension with the
normalization of the principal component of the first jet scheme of the
rotation quotient, and compute its conductor. The proof uses the action of
$\SL_4$ on a rank-three quadratic form and on bivectors. Varying the rank
of the form also gives the multigraded Hilbert function.
\end{abstract}
\maketitle
\section{Two ways to take first-order invariants}\label{sec:intro}

Let $\omega_1(t),\ldots,\omega_m(t)$ be vectors observed in a rotating
frame. At time zero write $s_i=(\omega_i,v_i)$ with
$v_i=\dot\omega_i(0)$. Differentiating $R(t)\omega_i(t)$ gives the action
\begin{equation}\label{eq:action}
  (\omega_i,v_i)\longmapsto
  (R\omega_i,Rv_i+t_0\times R\omega_i),
  \qquad R\in\SO_3,\quad t_0\in\R^3,
\end{equation}
where $R=R(0)$ and $\dot R(0)R^{-1}x=t_0\times x$.
The same formula gives the adjoint action of $\SE(3)$ on its Lie
algebra. We call each ordered pair a \emph{twist}. We allow zero twists,
retain their scales, and impose no independence conditions.

Take $\kk=\R$ or $\C$ and $V=\kk^3\oplus\kk^3$. All scalar products are
bilinear. Write $R_m=\kk[V^m]^{\SE(3)}$ for the polynomial invariants of
the simultaneous action \eqref{eq:action}. For $a=(\omega_a,v_a)$,
and likewise for $b,c$, put
\begin{align*}
 G(a,b)&=\omega_a\cdot\omega_b, &
 B(a,b)&=\omega_a\cdot v_b+v_a\cdot\omega_b,\\
 F(a,b,c)&=\det(\omega_a,\omega_b,\omega_c), &
 T(a,b,c)&=[z]\det(\omega_a+zv_a,\omega_b+zv_b,\omega_c+zv_c).
\end{align*}
Here $[z]$ extracts the coefficient of $z$. We write $G_{ij}=G(s_i,s_j)$
and use the same subscript convention for $B,F,T$. The classical rotation
invariants are generated by $G,F$. Their derivatives are $B,T$.
Write $A_m\subset R_m$ for the algebra generated by evaluations of these
four forms on the input twists, including diagonal pairings.
For $I=(i_1<\dots<i_6)$ set
\[
 D_I=D(s_{i_1},\ldots,s_{i_6}),\qquad
 D(a_1,\ldots,a_6)=
 \det\begin{pmatrix}\omega_{a_1}&\cdots&\omega_{a_6}\\
                      v_{a_1}&\cdots&v_{a_6}\end{pmatrix}.
\]
We use the angular coordinates first throughout.

\begin{theorem}\label{thm:main}
For all $m\geq 1$,
\[
 R_m=A_m[D_I:|I|=6]=\overline{A_m},
 \qquad A_m=R_m\ \Longleftrightarrow\ m\leq5,
\]
where the bar denotes integral closure in $\operatorname{Frac}(A_m)$.
For $m\geq6$ the conductor of $A_m$ in $R_m$ is the ideal of $A_m$
generated by the entries of $G,F,T$.
\end{theorem}

The determinant already exhibits the obstruction. Give each $\omega$
coordinate weight $1$ and each $v$ coordinate weight $-1$. The weights of
$G,B,F,T,D$ are $2,0,3,1,0$, respectively. Thus the weight-zero part
of $A_m$ consists of polynomials in $B$ alone. Swapping the two
three-dimensional blocks in every column fixes $B$ and negates every
$D_I$. As $D_I$ is nonzero, it cannot belong to $A_m$.
The difficult direction is to show that the determinants exhaust the
obstruction, even in high degrees with repeated inputs.

\subsection{First jets and the principal component}\label{sec:jets}
For the geometric statements work over $\C$. Let $W=(\C^3)^m$,
$K=\SO_3(\C)$, and $p:W\to Y=W\quot K=\Spec\C[W]^K$.
The first jet functor $J_1$ uses the dual numbers $\C[z]/(z^2)$.
Writing a group jet as $(1+zX)R$ gives $X^t=-X$. Identifying
$Xx=t_0\times x$ recovers \eqref{eq:action} on $J_1W=V^m$. Thus
\[
 A_m=\im\bigl((J_1p)^*:\C[J_1Y]\longrightarrow
              \C[J_1W]^{J_1K}\bigr),\qquad R_m=\C[J_1W]^{J_1K}.
\]
Indeed, values and first derivatives of generators generate the image
by the product rule. The reduced closure of $J_1(Y_{\rm sm})$ in
$J_1Y$ is called the \emph{principal component}. Its coordinate ring
is $A_m$. To see this, generic smoothness gives a dense open in $W$
mapping smoothly into $Y_{\rm sm}$. Its image contains a nonempty open
over which tangent vectors lift at smooth preimages. The jets of that
open are dense in $J_1(Y_{\rm sm})$. Conversely, the jets above the
chosen open in $W$ are dense in $J_1W$, so the entire image lies in
the principal component after taking closure. This argument makes no
assumption on other components or nilpotents of $J_1Y$.

In particular Theorem~\ref{thm:main} identifies $\Spec R_m$ with the
normalization of this principal component. For $m\geq6$ a distinction
arises between the image and its closure. On actual first jets the
pairings determine the signed determinants pointwise. Certain limiting
values of the invariants have two lifts to the normalization
(Example~\ref{ex:boundary}).

\subsection{Earlier work and strategy}
Crook and Donelan \cite{CD} used SAGBI bases for two twists.
Daher and Donelan \cite{DD} developed dualization, proved rational
generation for three twists and conjectured polynomial generation in
that case. In jet language the three-twist assertion follows from
Linshaw, Schwarz and Song \cite[Theorem~4.7]{LSS}, with three copies of
the standard $\SO_3$ module and jet order one. Their complete intersection
argument in that theorem does not cover four or more copies.
Selig and Donelan \cite[Eq.~(6)]{SD} related the square of the six-twist
determinant to reciprocal products. Donelan \cite[slide~18]{Don} posed
the question of further multi-twist invariants.

There is an older invariant problem behind this one. Das Gupta and
Turnbull \cite[\S5]{DGT} tabulated simultaneous invariants of a
quaternary quadric and linear complexes. We identify the twist action
with the stabilizer action at a rank-three quadric and prove generation
directly using the special orthogonal tensor theorem. Section~\ref{sec:quadric}
compares the two lists and derives a generating set for the variable
quadric from the rank-three result. Our proof does not require the
completeness of the classical list.

\section{A rank-three quadric and its stabilizer}\label{sec:transfer}

We work over $\C$ and return to the real case in Section~\ref{sec:normal}.
Let $E=\C^4$ have ordered basis $e_0,e_1,e_2,e_3$ and volume form
$\vol_E$ of value one on this basis. Identify $V$ with $\ext^2 E$ by
\begin{equation}\label{eq:coordinates}
  (\omega,v)\longmapsto
  \sum_{(i,j,k)\ \mathrm{cyclic}}\omega_i e_j\wedge e_k+
  \sum_{i=1}^3 v_i e_0\wedge e_i,
\end{equation}
where cyclic means cyclic permutations of $(1,2,3)$.
Then $\vol_E(x\wedge y)=B(x,y)$, a nondegenerate symmetric form.
The map $L=\SL(E)\to\SO(V,B)$ is onto. Its differential is nonzero,
hence injective by simplicity, and both groups have dimension $15$.
The image is therefore the whole connected target. The finite kernel is
central by connectedness and consists of $\{\pm1\}$, since scalar matrices act on
bivectors by their squares.

Let $S=\Sym^2 E^*$, with the action $(gq)(u,w)=q(g^{-1}u,g^{-1}w)$.
The stabilizer $H$ of $q_0=\operatorname{diag}(0,1,1,1)$ in $L$ is
\[
  H=\left\{\begin{pmatrix}\det A& b^t\\0&A\end{pmatrix}
     : A\in\OO_3(\C),\ b\in\C^3\right\}.
\]
Indeed the radical must be preserved, and the induced map on the
quotient is orthogonal. Multiplication by $-1$ allows us to take
$\det A=1$ without changing the action on $V$. Substitution in
\eqref{eq:coordinates} then gives
$(\omega,v)\mapsto(A\omega,Av-A(b\times\omega))$.
This is \eqref{eq:action} with $t_0=-Ab$. In particular $R_m=\C[V^m]^H$.

\begin{lemma}\label{lem:transfer}
Put $X=\{q\in S:\det q=0\}$. Restriction and evaluation induce
\[
 \C[S\times V^m]^L \ \twoheadrightarrow\
 \C[X\times V^m]^L\ \xrightarrow[\ q=q_0\ ]{\ \sim\ }\ R_m .
\]
The kernel of the composite is generated by $\det q$ in the invariant ring.
\end{lemma}
\begin{proof}
Every symmetric form of rank three is congruent to $q_0$.
Rescaling on the radical adjusts the determinant of the change of basis,
so these forms constitute a single $L$-orbit $U$. Lower ranks occur as
limits. Thus $X$ is irreducible and the determinant is reduced since its
differential is nonzero at $q_0$. Its singular locus consists of forms
of rank at most two, by the cofactor formula. The rank-two stratum has
dimension $4+3=7$, from the kernel two-plane and the form on the quotient.
The complement of $U$ in the nine-dimensional hypersurface $X$ therefore
has codimension two. Serre's criterion gives normality, since a
hypersurface is Cohen--Macaulay.

For $f\in\C[V^m]^H$ the rule
\[
 \widetilde f(gq_0,x)=f(g^{-1}x)
\]
gives a regular invariant on $U\times V^m$. Indeed the right-hand side is
regular on $L\times V^m$ and agrees on the two projections of the fiber
product over $U\times V^m$, by $H$-invariance. Regular functions descend
along this smooth surjection. Normality of $X\times V^m$ now extends
$\widetilde f$ uniquely over the complement of codimension two.
This gives the inverse to evaluation. Exactness of $L$-invariants in
characteristic zero gives the surjection. A multiple of $\det q$ which
is invariant has invariant quotient, since $\det q$ is invariant and
the polynomial ring is a domain.
\end{proof}

\subsection{From a quadratic form to a three-form}
We next realize the additional input $q$ as a tensor on $V$.
For $\ell\in E^*$ write $c_\ell(u\wedge w)=\ell(u)w-\ell(w)u$.

\begin{lemma}\label{lem:phi}
There is an $L$-equivariant linear embedding
$\Phi:S\longrightarrow\ext^3 V^*$ determined by
\begin{equation}\label{eq:phi}
 \ell(w)\Phi(\ell^2)(x,y,z)
    =\vol_E(w,c_\ell x,c_\ell y,c_\ell z).
\end{equation}
It satisfies $\Phi(q_0)=T$.
\end{lemma}
\begin{proof}
The three contractions belong to $\ker\ell$. For $\ell\ne0$ the right
side as a linear form in $w$ is thus proportional to $\ell$. Setting
$w=e_i$ gives a cubic in $\ell$ vanishing on $\ell_i=0$, hence divisible
by $\ell_i$. The four quadratic quotients coincide on a dense open set.
Polarization gives a linear map on $S$, and \eqref{eq:phi} gives
equivariance. Write $\alpha_i,\beta_i$ for the six coordinate covectors
$d\omega_i,dv_i$ of \eqref{eq:coordinates}. For $(i,j,k)$ cyclic and
$e^i$ the dual basis covector, substitution with $w=e_i$ gives
\[
 \Phi((e^i)^2)=\beta_i\wedge\alpha_j\wedge\alpha_k .
\]
Summing gives $T$. The nonzero map $\Phi$ is injective by irreducibility
of $\Sym^2 E^*$.
\end{proof}

\section{Reduction of invariant tensors}\label{sec:contractions}

Since $L$ is reductive, the inclusion in Lemma~\ref{lem:phi} has an
equivariant linear retraction. A polynomial supplied by
Lemma~\ref{lem:transfer} therefore lifts to an invariant polynomial of
an arbitrary three-form on $V$ and $m$ vectors. After this replacement
the group acts through $\SO(V,B)$. Polarize in every variable, regard
three-forms as alternating covariant tensors, and identify $V^*$ with
$V$ by $B$. The special orthogonal tensor theorem
\cite[Theorem~2.1 and Remark~2.2]{LZ} expresses the resulting invariants
using pairings and the volume tensor. Alternation of each group of three
slots is equivariant, so the theorem for tensor powers applies here.
Setting the three-forms back to $T$ expresses every element of $R_m$ as
a sum of contractions of $T,B,D$ with the given vectors. We now remove
every internal contraction.

Define the vector $[a,b]$ and the endomorphism $N$ by
\[
 B([a,b],c)=T(a,b,c),\qquad B(Na,b)=G(a,b).
\]
Thus $Na=(0,\omega_a)$ and
\[
 [a,b]=(\omega_a\times\omega_b,\
                \omega_a\times v_b+v_a\times\omega_b).
\]
Write $B_a=B(a,-)$ and use $\iota_u$ for insertion into the first slot.
We use the exterior-product convention
$(\gamma_1\wedge\cdots\wedge\gamma_p)(u_1,\ldots,u_p)
=\det(\gamma_i(u_j))_{i,j=1}^p$, with no $1/p!$ factor, and extend by the shuffle sum.

\begin{lemma}\label{lem:vol}
The following identities hold with the choice of volume in
Section~\ref{sec:intro}.
\begin{align}
 D(a_1,\ldots,a_6)D(b_1,\ldots,b_6)&=-\det(B(a_i,b_j))_{i,j=1}^6,
                                      \label{eq:DD}\\
 \iota_{[a,b]}D&=B_a\wedge B_b\wedge T, \label{eq:DT}\\
 2\iota_{Na}D&=(\iota_a T)\wedge T. \label{eq:DN}
\end{align}
\end{lemma}
\begin{proof}
The matrix of $B$ interchanges the two three-dimensional blocks and
has determinant $-1$, giving \eqref{eq:DD}. Let $p_i,r_i$ denote the
angular and linear basis vectors, respectively. Then
\[
 B_{p_i}=\beta_i,\qquad B_{r_i}=\alpha_i,\qquad
 D=\alpha_1\wedge\alpha_2\wedge\alpha_3\wedge
   \beta_1\wedge\beta_2\wedge\beta_3 .
\]
Using $T=\sum_{\rm cyclic}\beta_i\wedge\alpha_j\wedge\alpha_k$ gives
\[
 \beta_1\wedge\beta_2\wedge T=\iota_{p_3}D,\qquad
 \beta_1\wedge\alpha_2\wedge T=\iota_{r_3}D.
\]
For two linear inputs or $p_i,r_i$ both sides vanish. Simultaneous
signed permutations of determinant one and skew symmetry give all
remaining basis pairs. Finally
$\iota_{p_1}T=\beta_2\wedge\alpha_3-\beta_3\wedge\alpha_2$.
Wedging with $T$ gives $2\iota_{r_1}D$. Cyclic permutation gives the
other two angular cases. For $r_i$ the wedge vanishes because each
term has four angular covectors.
\end{proof}

\begin{proposition}\label{prop:generation}
The evaluations of $G,B,F,T,D$ generate $R_m$.
\end{proposition}
\begin{proof}
By \eqref{eq:DD} at most one copy of $D$ need be kept. In all
contractions a pairing $B$ adjacent to $B^{-1}$ cancels, and a closed
loop of pairings gives a scalar. A contraction of two slots of $D$ is
zero by skew symmetry. If a slot of $D$ contracts against a slot of
$T$, then \eqref{eq:DT} removes $D$. This is an identity of tensors
and is valid even if further slots are contracted together. Any
surviving $D$ is evaluated entirely on input vectors.

For bilinear forms $L_1,L_2$ abbreviate
\[
 P(L_1,L_2)=L_1(a,c)L_2(b,d)-L_1(a,d)L_2(b,c).
\]
A repeated star below means one contraction by $B^{-1}$. Up to
permutation of arguments the remaining nonzero contractions are
\begin{align}
 T(a,b,*)T(*,c,d)&=P(G,B)+P(B,G),\label{eq:TT}\\
 F(a,b,*)T(*,c,d)&=P(G,G),\label{eq:FT}\\
 G(a,*)T(*,b,c)&=F(a,b,c).\label{eq:GT}
\end{align}
For \eqref{eq:TT} the left side is $B([a,b],[c,d])$. It is the
coefficient of $z$ in the scalar product of the two cross products
formed from $\omega_i+zv_i$. The constant term is the left side of
\eqref{eq:FT}. The vector identity
$(u\times v)\cdot(w\times x)=(u\cdot w)(v\cdot x)-(u\cdot x)(v\cdot w)$
gives both formulas. Equation~\eqref{eq:GT} follows by inserting $Na$
into $T$.

The contractions $FF,FG,GG$ vanish because $B^{-1}$ pairs angular
covectors only with linear ones. Internal traces vanish by alternation
or by $\operatorname{tr}N=0$. Equations \eqref{eq:TT}--\eqref{eq:GT}
decrease the number of contracted pairs, and cancellation of a metric
on an edge does so as well. The surviving terms are products of the
five stated types. Each type is invariant, the determinant because the
matrix in \eqref{eq:action} has determinant one.
\end{proof}

\section{Normalization and the conductor}\label{sec:normal}

\subsection{Recovering the determinant}
For any six selected columns write $J=\binom{W}{U}$ with angular block
$W$ and linear block $U$. In the following formula $G=W^tW$ and
$B=W^tU+U^tW$ denote the two matrices on those columns. For any
three-element subset $P$ of the six positions, subscripts $P$ on $W,U$
select columns. We have
\begin{equation}\label{eq:recover}
 \begin{pmatrix}G_{P,:}\\B_{P,:}\end{pmatrix}
 =\begin{pmatrix} W_P^t&0\\ U_P^t&W_P^t\end{pmatrix}J,
 \qquad
 \det\begin{pmatrix}G_{P,:}\\B_{P,:}\end{pmatrix}
 =\det(G_{P,P})\det J .
\end{equation}
The denominator $\det(G_{P,P})=\det(W_P)^2$ is a nonzero polynomial.
Thus each $D_I$ lies in $\operatorname{Frac}(A_m)$. It is integral by
\eqref{eq:DD}, since $D_I^2=-\det(B_{I,I})$ in the full pairing matrix.
By Proposition~\ref{prop:generation} the extension is finite and
birational. The ring $R_m$ is normal. Indeed, an element of its fraction
field integral over $R_m$ is integral over the ambient polynomial ring,
hence is a polynomial, and is invariant as a quotient of invariants.
This proves the normalization assertion.

Formula \eqref{eq:recover} also recovers the signed determinant from
the pairings on every actual input. If all the denominators vanish
then $\rank W<3$, forcing $\det J=0$. This pointwise rule need not
extend to the closure of the image.

\subsection{Where normalization changes the ring}
Write $A=A_m$, $R=R_m$, and denote the weight spaces from
Section~\ref{sec:intro} by $A^{(j)},R^{(j)}$. Both rings are
nonnegatively graded. Put $\frc=(G_{ij},F_{ijk},T_{ijk})A$, with all
allowable indices. This is the ideal of positive weights in $A$.

\begin{lemma}\label{lem:positive}
For every $I$ one has $\frc D_I\subseteq\frc$.
Consequently $R^{(j)}=A^{(j)}$ for every $j>0$.
\end{lemma}
\begin{proof}
For any $u,d\in V$ multilinearity gives
\begin{equation}\label{eq:cramer}
 D(a_1,\dots,a_6)B(u,d)=
 \sum_{i=1}^6 B(a_i,d)D(a_1,\ldots,a_{i-1},u,a_{i+1},\ldots,a_6).
\end{equation}
This follows from Cramer's rule on a basis and hence holds identically.
With $u=Nb$ the left side has factor $G(b,d)$ and
\eqref{eq:DN} expresses each replacement determinant in products of
two $T$'s. With $u=[b,c]$ the factor is $T(b,c,d)$ and
\eqref{eq:DT} gives products of two $B$'s and a $T$. In this last
substitution replacing $d$ by $Nd$ gives the factor $F(b,c,d)$,
while $B(a_i,Nd)=G(a_i,d)$. This proves the containment.
Every positive-weight monomial in the generators of $R$ has a factor
from $\frc$. Repeated use of the containment puts it in $\frc$.
\end{proof}

\begin{proof}[Completion of the proof of Theorem~\ref{thm:main}]
It remains to compute $\{a\in A:aR\subseteq A\}$ when $m\geq6$.
Lemma~\ref{lem:positive} gives one inclusion. If $a$ belongs to the
conductor then $a^{(0)}D_{1\ldots6}\in A^{(0)}$, by taking the
weight-zero part of $aD_{1\ldots6}$. The block interchange fixes
$A^{(0)}$ pointwise and negates the determinant. Hence $a^{(0)}=0$,
giving the reverse inclusion. The argument in Section~\ref{sec:intro}
and Proposition~\ref{prop:generation} give the threshold.

For $\R$, real rotations are Zariski dense in $\SO_3(\C)$, for
example by the Cayley parametrization on a dense open set, and real
translations are dense in the complex translations. A real polynomial
invariant therefore complexifies to one for the complex group.
Taking real parts of its expression in the five real families proves
real generation. The normalization, weight and conductor arguments
above apply over either field.
\end{proof}

\begin{corollary}\label{cor:locus}
Over $\C$, for $m\geq6$ the nonnormal locus of $\Spec A_m$ is the
closed set $G=F=T=0$. With its reduced structure it is the variety of
symmetric $m\times m$ matrices of rank at most six. Above its rank-six
stratum the normalization has two distinct points in each geometric
fiber. Above smaller ranks there is one point set-theoretically.
\end{corollary}
\begin{proof}
The support of the finite $A$-module $R/A$ is the zero set of its
annihilator, the conductor. Lemma~\ref{lem:positive} identifies the
quotient rings along it as
\[
 A/\frc=\C[B_{ij}],\qquad R/\frc=\C[B_{ij},D_I].
\]
Here and below brackets denote the subalgebras generated by the actual
polynomials, with all their relations. The pairing matrices on $V^m$
are exactly the symmetric matrices of rank at most six, by congruence
over $\C$. Thus $\frc$ is prime in $A$. At rank six a principal
six-row minor is nonzero, as one sees by choosing six basis columns in
a Gram realization. Its determinant fixes the square of the corresponding
$D_I$, and the mixed products in \eqref{eq:DD} then fix all other
determinants once a sign is chosen. Both choices occur by applying a
reflection. At lower rank all $D_I$ vanish at geometric points.
\end{proof}

\begin{example}\label{ex:boundary}
For $m=6$ let $J_+(t)=\operatorname{diag}(tI_3,t^{-1}I_3)$ for $t\ne0$
and obtain $J_-(t)$ by interchanging its first and fourth columns.
Both have the constant pairing matrix
$B=\left(\begin{smallmatrix}0&I_3\\I_3&0\end{smallmatrix}\right)$.
All positive-weight generators tend to zero as $t\to0$, whereas the
two determinants are $+1$ and $-1$. Thus the same limiting point in
$\Spec A_6$ has two lifts. No actual input gives those limiting data.
Indeed $G=0$ precludes a nonsingular three-column angular block,
contradicting $\det B\ne0$ by \eqref{eq:DD}.
\end{example}

\section{The multigraded Hilbert function}\label{sec:dimensions}

A different use of the rank-three orbit allows the dimensions to be
computed before any tensor reductions. Throughout this section we grade
by the degrees in the $m$ labeled twists.

\begin{proposition}\label{prop:hilbert}
Let $H_m(\mathbf t)$ be the multigraded Hilbert series of
$\C[(\C^3)^m]^{\SO_3}$. Then the Hilbert series of $R_m$ is
$H_m(\mathbf t)^2$.
\end{proposition}
\begin{proof}
The locus $X_1=\{q\in S:\det q=1\}$ is a single $L$-orbit. Indeed a
congruence taking the identity to such a form has determinant $\pm1$,
and a reflection in the source corrects the sign. Evaluation at the
identity identifies $\C[X_1\times V^m]^L$ with $\C[V^m]^{\SO_4}$ by
the same descent as in Lemma~\ref{lem:transfer}.

Filter $\C[X_1\times V^m]$ by degree in the coefficients of $q$.
The associated graded algebra is $\C[X\times V^m]$, since the top
part in $q$ of $(\det q-1)h$ is $(\det q)\operatorname{top}(h)$.
In each fixed twist multidegree each filtration step is finite
dimensional and $L$-stable. Exactness of invariants on successive
quotients identifies the associated graded of the invariant algebra
with the invariant algebra of the associated graded. The invariant
space in that multidegree on $X_1$ is finite dimensional by evaluation,
so its filtration stabilizes. Lemma~\ref{lem:transfer} gives equality
of the multigraded dimensions for the two fibers.

The Hodge star on $\ext^2 E$ for the identity form splits it into two
orthogonal nondegenerate three-spaces. The action of $\SO_4$ on these
spaces has image $\SO_3\times\SO_3$, since its kernel is finite and the
target is connected of dimension six. The two invariant algebras
therefore form a tensor product, with the two summands of each input
carrying the same variable $t_i$. This gives the square.
\end{proof}

Let $h_d$ be the dimension in multidegree $(1,\ldots,1)$ on $d$ twists,
and $a_j$ the corresponding number for the ordinary rotation action on
$j$ vectors. Then
\begin{equation}\label{eq:dimension}
 a_j=([z^0]-[z^1])(z^{-1}+1+z)^j,\qquad
 h_d=\sum_{j=0}^d\binom dj a_j a_{d-j}.
\end{equation}
Indeed the irreducible $\SO_3$ module of spin $\ell$ has weights
$-\ell,\ldots,\ell$, each once. Subtracting weight-one multiplicity
from weight-zero multiplicity counts trivial summands. The binomial
factor chooses which of the $d$ labels use the first Hodge summand.
Equivalently $h_d$ is the $d$th trace moment for the direct sum
representation of $\SO(3)\times\SO(3)$, tabulated in
\cite[Table~2]{EJ}.

\begin{center}
\begin{tabular}{@{}lrrrrrrrrr@{}}
\toprule
$d$ & 0 & 1 & 2 & 3 & 4 & 5 & 6 & 7 & 8\\
\midrule
$R_d$ multilinear & 1 & 0 & 2 & 2 & 12 & 32 & 140 & 534 & 2324\\
$A_d$ multilinear & 1 & 0 & 2 & 2 & 12 & 32 & 139 & 534 & 2303\\
\bottomrule
\end{tabular}
\end{center}

To explain the second row, Lemma~\ref{lem:positive} leaves only
weight zero. In that weight the part fixed by block interchange is
$\C[B_{ij}]$ and the part on which it acts by $-1$ is spanned by
products of a single $D_I$ with pairings, by \eqref{eq:DD}.
This last part is the discrepancy. At degree six it has dimension one,
and at odd degrees it vanishes. At degree eight it is spanned by
\[
 B(s_i,s_j)D(s_1,\ldots,\widehat{s_i},\ldots,\widehat{s_j},\ldots,s_8)
 \qquad(1\leq i<j\leq8).
\]
The hats denote omissions. Equation~\eqref{eq:cramer} with $u=s_8$
eliminates all pairs involving label eight. The remaining $21$ terms
are independent. For a chosen pair $i,j\leq7$ set $s_i=s_j=s_8$ equal
to the first vector of a $B$-orthonormal basis over $\C$ and fill the
other positions with the five remaining basis vectors. Only the chosen
term survives. In particular, equality in multilinear degree seven
coexists with strict inclusion of the two rings on seven twists.

\section{Comparison with the classical quadric problem}\label{sec:quadric}

A linear complex in projective three-space is specified by a linear
functional on Pl\"ucker coordinates. Via the volume pairing on
$\ext^2 E$ its coefficients may be treated as a bivector. We use
arbitrary bivectors throughout, without imposing the equation for
decomposability. We now return to the variable quadric $q\in S$.

Write $q^\flat:E\to E^*$ for the map of the form and
$x^\flat=\vol_E(x\wedge-)\in\ext^2 E^*$ for a bivector $x$.
The following forms lift $G,T,F$, respectively.
\begin{align*}
 G_q(x,y)&=\pair{(\ext^2 q^\flat)x}{y},\\
 T_q(x,y,z)&=\Phi(q)(x,y,z),\\
 F_q(x,y,z)&=\Phi_{E^*}(\adj q)(x^\flat,y^\flat,z^\flat).
\end{align*}
Here the first pairing is ordinary evaluation on a bivector.
The map $\Phi_{E^*}$ uses the dual volume in \eqref{eq:phi}.
The adjugate is the cubic tensor in $\Sym^2 E$ given on invertible
forms by $(\det q)q^{-1}$. These definitions are $L$-equivariant and
yield simultaneous invariants. Indeed
$\ext^2 q_0^\flat$ selects the angular block, and
$\adj q_0=e_0^2$ selects the angular triple after the two blocks
have been interchanged by $x\mapsto x^\flat$.

\begin{corollary}\label{cor:variable}
The invariant algebra $\C[S\times V^m]^L$ is generated by
$\det q$ and the evaluations of $B,G_q,T_q,F_q,D$.
\end{corollary}
\begin{proof}
By Lemma~\ref{lem:transfer} and Proposition~\ref{prop:generation}
these forms generate modulo $\det q$. All lifts are homogeneous in
$q$, of degrees $0,2,1,3,0$, respectively. Given a homogeneous
invariant $f$ of $q$-degree $d$, choose an expression $P$ in the lifts
with the same restriction. Since $(\det q)$ is homogeneous in $q$,
taking the degree-$d$ part of $f-P\in(\det q)$ gives
$f-P_d\in(\det q)$, where $P_d$ is still an expression in the
homogeneous lifts. The difference is $\det q$ times an
invariant of degree four less. Induction finishes the proof.
\end{proof}

\subsection{The seventh type in the classical list}
The seven scalar types in Das Gupta and Turnbull
\cite[\S5, p.~64]{DGT} include the discriminant, the complex pairing,
the pairing induced by the quadric, two triple forms and the
six-complex determinant. In the conventions above these correspond,
up to nonzero scalar conventions, to $\det q,B,G_q,T_q,F_q,D$.
Indeed their symbols $a,A,\alpha$ encode the form, its second
compound and its adjugate, respectively. The contractions with two
copies of $a$ and three complexes give \eqref{eq:phi} on a rank-one
form $\ell^2$, hence on its linear span. The dual contraction gives
$F_q$. Their list also includes the type $(AK)(KLMNQA)$.

Here is a reduction of that last type. Let $N_q$ be defined by
$B(N_qx,y)=G_q(x,y)$. In the classical notation the two occurrences
of $A$ in $(AK)(AL)$ give the second compound pairing. Consequently
pairing the $A$ of the six-complex chain with $(AK)$ inserts $N_qK$
into the corresponding slot, up to a fixed scalar. More explicitly,
the contraction of the second compound tensor with $K$ is the
functional $G_q(K,-)$, which becomes $N_qK$ via $B$. By the expansion
of the chain in \cite[Eq.~(11)]{DGT}, the chain before this insertion
is an $L$-invariant multilinear form on six bivectors. In alternating
matrix notation it is, up to the sign convention for duality,
\[
 \operatorname{tr}(x_1 x_2^\flat x_3 x_4^\flat x_5 x_6^\flat).
\]
Indeed, writing $x_1,x_3,x_5$ as simple wedges and expanding the trace
alternates each of the three corresponding pairs of vectors, as in the
symbolic expression. Simple wedges span $\ext^2 E$. The surjection
$L\to\SO(V,B)$ and the orthogonal tensor theorem express it as a
linear combination of products of three $B$'s and $D$. Inserting
$N_qK$ in a pairing gives $G_q$. For the volume term one has
\begin{equation}\label{eq:universal}
  2\iota_{N_qx}D=(\iota_x T_q)\wedge T_q .
\end{equation}
In fact this holds at $q_0$ by \eqref{eq:DN}, hence on the entire
rank-three orbit by equivariance. The difference is quadratic in $q$
and vanishes on the irreducible quartic $\det q=0$, so it vanishes
everywhere. Thus the seventh type is redundant even before specialization.

The comparison concerns the scalar invariants only. The classical
paper also studies concomitants with auxiliary point, line and plane
variables. Passing from the variable quadric to \emph{all} invariants
of its rank-three stabilizer requires the extension argument in
Lemma~\ref{lem:transfer}. Substituting $q=q_0$ into a list of
invariants alone would only produce a subalgebra of $R_m$.

\section*{AI disclosure}
This research was developed through an iterative human--AI collaboration with
ChatGPT (OpenAI, GPT 6.3 Astra), which contributed substantially.

\end{document}